\documentclass[11pt]{article}
\usepackage[utf8]{inputenc}
\usepackage[english]{babel}
\usepackage{amssymb,amsmath}
\usepackage[usenames, dvipsnames]{color}
\usepackage{amsthm}
\usepackage{cite}
\usepackage{graphicx}
\usepackage{forest}
\usepackage{adjustbox}
\usepackage{float}
\usepackage{tabularx}
\let\OLDthebibliography\thebibliography
\renewcommand\thebibliography[1]{
  \OLDthebibliography{#1}
  \setlength{\parskip}{0pt}
  \setlength{\itemsep}{0pt plus 0.3ex}
}
\theoremstyle{definition}

\theoremstyle{plain}

\newtheorem{theorem}{Theorem}
\newtheorem{lemma}{Lemma}

\begin{document}
\title{Exact factorization by nilpotent subgroups, and a skew brace with nilpotent multiplicative group and non-solvable additive group}
\author{Baojun Li, Timur Nasybullov, L\"u Gong}
\date{}
\maketitle
\begin{abstract}
In the present paper we construct a sequence of finite solvable groups $G_n$, such that the derived length of $G_n$ is equal to $\lfloor {\rm log}_2(n)\rfloor$, and $G_n$ can be written as $G_n=A_nB_n$, where $A_n\leq G_n$ is abelian, $B_n\leq G_n$ is nilpotent of class $2$, and $A_n\cap B_n=1$. These groups  give a negative answer to Problem~14.43 from the Kourovka notebook. Using groups $G_n$ we construct a skew brace $(A,\oplus,\odot)$, such that $(A,\odot)$ is nilpotent, and $(A,\oplus)$ is not solvable. This skew brace gives a positive answer to Problem~19.90(b) from the Kourovka notebook.

~
\end{abstract}

\section{Introduction}
How much does a factorization tell us about the derived length of a finite group? If $G=AB$, and both factors are abelian, then by Ito's theorem $G$ must be metabelian \cite{Ito}. If $G=AB$, and both factors are nilpotent, then by the Kegel-Wielandt's theorem $G$ must be solvable \cite{Kegel}. Cossey and Stonehewer showed that the sum of the nilpotency classes of the factors can be smaller than the derived length of $G$ \cite{CS}. In the Kourovka notebook \cite[Problem~14.43]{KN} Kazarin asks whether the derived length of $G$ can be bounded by a linear function of nilpotency classes of $A$ and $B$. In \cite[Conjecture~6.4]{Caprace} Caprace and De Medts ask the same question without imposing the condition of linearity.

In the present paper we introduce the family of groups $G_n(T)$ and prove the following main theorem, which gives the negative answer to the formulated question.\medskip

\noindent \textbf{Theorem~\ref{maintheorem}.} {\it For $n\geq 1$ we have $G_n(L)=G_n(N)G_n(M)$, and $G_n(N)\cap G_n(M)=1$. Moreover,
\begin{itemize}
\item[(i)] for $n\geq 1$ the group $G_n(N)$ is abelian;
\item[(ii)] for $n\geq 2$ the group $G_n(M)$ is nilpotent of class $2$;
\item[(iii)] for $n\geq 1$ the group $G_n(L)$ is solvable of class $\lfloor {\rm log}_2(n)\rfloor$.\medskip
\end{itemize}}

Using groups $G_n(L)$ we answer an open problem \cite[Problem~19.90]{KN} about skew braces. A skew brace $A=(A,\oplus,\odot)$ is an algebraic system with two binary algebraic operations  $\oplus$, $\odot$ such that $A_{\oplus}=(A,\oplus)$, $A_{\odot}=(A,\odot)$ are groups and the equality
\begin{equation}\label{mainleft}
a\odot(b\oplus c)=(a\odot b)\ominus a \oplus (a\odot c)
\end{equation}
holds for all $a,b,c\in A$, where $\ominus a$ denotes the inverse of an element $a$ with respect to the operation~$\oplus$. The group $(A,\oplus)$ is called the additive group of a skew brace $A$, and the group $(A,\odot)$ is called the multiplicative group of a skew brace $A$. 

Equality (\ref{mainleft}) makes the additive group $(A, \oplus)$ and the multiplicative group $(A, \odot)$ of a skew brace $A$ strongly connected with each other. The following problems formulated in \cite[Problem 19.90]{KN} tell about some of such connections.
\begin{itemize}
\item[(a)]  Does there exist a  skew brace $A$ with solvable group $(A, \oplus)$ but non-solvable group $(A,\odot)$? 
\item[(b)]  Does there exist a skew brace $A$ with nilpotent group $(A,\odot)$ but non-solvable group $(A, \oplus)$?
\item[(c)]  Does there exist a finite skew brace $A$ with solvable group $(A, \oplus)$ but non-solvable group $(A,\odot)$?
\item[(d)] Does there exist a finite skew brace $A$ with nilpotent group $(A,\odot)$ but non-solvable group $(A, \oplus)$?
\end{itemize}

The formulated questions are studied, for example, in \cite{Byo, SV, pr2doo, Nas, Trap, GorNas, NasZad, DFT, Dam1, Dam2}. Question (a) is answered positively in \cite{Nas}. Question (c) is answered positively in the recent preprint \cite{DFT}. Question (d) is answered negatively in \cite{pr2doo}. Question (b) remains open. In the present paper using groups $G_n(L)$ we construct an example of a skew brace $(A,\oplus,\odot)$, such that $(A,\odot)$ is nilpotent, but $(A,\oplus)$ is not solvable. This gives an affirmative answer to question \cite[Problem 19.90(b)]{KN}.

~\\
\noindent \textbf{Acknowledgements.} The authors were supported by a National Natural Science Foundation of China (12371021).

\section{Groups $G_n(T)$ and their properties}
For a field $k$ we denote by ${\rm M}_3(k)$, ${\rm GL}_3(k)$ the set of all $3\times 3$ matrices, and the set of all invertible $3\times 3$ matrices over $k$. For $1\leq i,j\leq 3$ we denote by $E_{i,j}$ the usual matrix units in ${\rm M}_3(k)$. The identity matrix in ${\rm M}_3(k)$ is denoted by $1$. For $X,Y\in {\rm M}_3(k)$ we denote by $[X,Y]=XY-YX$. For a subset $A$ of ${\rm M}_3(k)$ we denote by $\mathcal{L}(A)$ the subspace of the vector space ${\rm M}_3(k)$ generated by $A$.

Let $k=\mathbb{F}_2$. Denote by 
\begin{align}\label{multrules}
 e=E_{12}+E_{23},&&f=E_{21}+E_{32},&&h=E_{11}+E_{33},&&u=E_{13},&&v=E_{31},
\end{align}
and let $L=\mathcal{L}(e,f,h,u,v)$. Since the nonzero brackets between distinct basis elements, up to symmetry in characteristic two, are
\begin{align}\label{bracketformulas}
 [e,f]=h,&& [e,h]=e,&& [f,h]=f,&& [e,v]=f,&& [f,u]=e,&& [u,v]=h,
\end{align}
$L$ is a Lie algebra. In \cite[Section~2]{Zusmanovich} it is proved that $L$ is non-solvable Lie algebra, which can be written as a direct sum of two subalgebras, such that one of them is abelian, and another one is nilpotent of class two. More precisely, denote by $N=\mathcal{L}(h+e+u,h+f+v)$, $M=\mathcal{L}(u,h,v)$. Then 
$$
 L=N\oplus M,
$$
and from (\ref{multrules}) it follows that $N$ is abelian and $[M,M]=kh\subseteq Z(M)$, i.~e. $M$ is nilpotent of class~$2$. Moreover, for the subalgebra $D=\mathcal{L}(e,f,h)$ we have $[D,D]=D$, hence, $L$ is not solvable. From formulas~(\ref{bracketformulas}) it follows that $D=[D,D]=[D,L]=[L,L]$.

For $n\geq 0$ denote by $k[x_1,x_2,\dots,x_n]$ the polynomial ring with variables $x_1,x_2,\dots,x_n$ over $k$, and let $(x_1^2,x_2^2,\dots,x_n^2)$ be the ideal of $k[x_1,x_2,\dots,x_n]$ generated by $x_1^2,x_2^2,\dots,x_n^2$. Denote by
$$R_n=k[x_1,x_2,\dots,x_n]/(x_1^2,x_2^2,\dots,x_n^2),$$
and let $x_i$ denotes the image of $x_i$ in $R_n$. 

For $S\subseteq\{1,2,\dots,n\}$ denote by $x_S=\prod_{i\in S}x_i$, where $x_{\varnothing}=1$. Then the elements $x_S$ form a $k$-basis of $R_n$. 
For $S,P\subseteq\{1,2,\dots,n\}$ we have the following multiplication rules in $R_n$ 
\begin{equation}\label{zeromult}x_Sx_P=\begin{cases}x_{S\sqcup P},&S\cap P=\varnothing,\\
0,&S\cap P\neq\varnothing.
\end{cases}
\end{equation}

If $X\in {\rm M}_3(k)$, and $\varnothing\neq S\subseteq\{1,2,\dots,n\}$, then for the matrix $(1+x_SX)\in {\rm M}_3(R_n)$ we have
\begin{equation}\label{involution}
(1+x_SX)(1+x_SX)=1+2x_SX+x_s^2X^2=1,
\end{equation}
i.~e. $1+x_SX$ is invertible, and $(1+x_SX)^{-1}=(1+x_SX)$.

If $G$ is a group, then for $g,h\in G$ we denote by $[g,h]=g^{-1}h^{-1}gh$ the group commutator of $g,h$. If $G$ is a group of matrices, then it will be clear from the context when $[g,h]=g^{-1}h^{-1}gh$ denotes the group commutator, and when it denotes the Lie bracket $[g,h]=gh-hg$. The following statement gives a useful relations between group commutators and Lie brackets.

\begin{lemma}\label{group commutator}Let $\varnothing\neq S, P\subseteq\{1,2,\dots,n\}$,  $X,Y\in {\rm M}_3(k)$. Then for $1+x_SX, 1+x_PY\in {\rm M}_3(R_n)$ we have $[1+x_SX,1+x_PY]=1+x_Sx_P[X,Y]$.
\end{lemma}
\begin{proof}From equality (\ref{involution}) for every $\varnothing\neq S\subseteq\{1,2,\dots,n\}$ we have $(1+x_SX)^{-1}=(1+x_SX)$. Therefore using (\ref{zeromult}) for $\varnothing\neq S, P\subseteq\{1,2,\dots,n\}$ the group commutator $[1+x_SX,1+x_PY]$ can be written as
\begin{align}
\nonumber[1+x_SX,1+x_PY]&=(1+x_SX)(1+x_PY)(1+x_SX)(1+x_PY)\\
\nonumber&=(1+x_SX+x_PY+x_Sx_PXY)(1+x_SX+x_PY+x_Sx_PXY)\\
\nonumber&=1+x_SX+x_PY+x_Sx_PXY\\
\nonumber&~~~~+x_SX+x_S^2X^2+x_Sx_PXY+x_S^2x_PX^2Y\\
\nonumber&~~~~+x_PY+x_Sx_PYX+x_P^2Y^2+x_Sx_P^2YXY\\
\nonumber&~~~~+x_Sx_PXY+x_S^2x_PXYX+x_Sx_P^2XY^2+x_S^2x_P^2XYXY\\
\nonumber&=1+x_sx_PXY+x_Sx_PYX\\
\nonumber&=1+x_Sx_P[X,Y].
\end{align}
The lemma is proved.
\end{proof}

For a Lie subalgebra $T\le L$ define the group
$$
 G_n(T)=\langle 1+x_S X~|~\varnothing\ne S\subseteq\{1,2,\ldots,n\},\ X\in T\rangle
 \le \mathrm{GL}_3(R_n).
$$

\begin{lemma}\label{lem:split}
For $n\ge1$ the group $G_n(T)$ can be written as the semidirect product
$$
 G_n(T)=K_n(T)\rtimes G_{n-1}(T),
$$
where $K_n(T)=\langle1+x_SX~|~n\in S\subseteq\{1,2,\dots,n\}, X\in T\rangle$.
\end{lemma}
\begin{proof} First, let us prove that $K_n(T)$ is a normal subgroup of $G_n(T)$. For $n\in S\subseteq\{1,2,\dots,n\}, X\in T$ and 
$\varnothing\ne P\subseteq\{1,2,\ldots,n\},\ Y\in T$ using Lemma~\ref{group commutator} we have
\begin{align*}
(1+x_PY)^{-1}(1+x_SX)(1+x_PY)&=(1+x_SX)[1+x_SX,1+x_PY]=(1+x_SX)(1+x_Sx_P[X,Y]).
\end{align*}
Therefore, the conjugate of the generator $1+x_SX$ of $K_n(T)$ by the generator $1+x_PY$ of $G_n(T)$ belongs to $K_n(T)$, and $K_n(T)$ is a normal subgroup of $G_n(T)$.

The generator $1+x_SX$ of $G_n(T)$ belongs to $K_n(T)$ if $n\in S$, and belongs to $G_{n-1}(T)$ if $n\notin S$. Hence, $G_n(T)$ is generated by $G_{n-1}(T)$ and $K_n(T)$, and since $K_n(T)$ is normal in $G_n(T)$, we have $G_n(T)=K_n(T)G_{n-1}(T)$.

Let us prove that $K_n(T)\cap G_{n-1}(T)=1$. For $n\in S,P\subseteq\{1,2,\dots,n\}$ denote by $S_1=S\setminus\{n\}$, $P_1=P\setminus\{n\}$. Then for $X,Y\in T$ we have
\begin{multline*}
(1+x_SX)(1+x_PY)=(1+x_nx_{S_1}X)(1+x_nx_{P_1}Y)=\\
=1+x_nx_{S_1}X+x_nx_{P_1}Y+x_n^2x_{S_1}x_{P_1}XY=1+x_n(x_{S_1}X+x_{P_1}Y).
\end{multline*}
Therefore, every element from $K_n(T)$ can be written in the form 
\begin{equation}\label{tensorproduct}1+x_n(x_{S_1}X_1+x_{S_2}X_2+\dots+x_{S_k}X_k),
\end{equation}
where $S_1,S_2,\dots,S_k\subseteq\{1,2,\dots,n-1\}$. It is clear that such an element belongs to $G_{n-1}(T)$ if and only if it is trivial. Hence, we have $K_n(T)\cap G_{n-1}(T)=1$ and $G_n(T)=K_n(T)\rtimes G_{n-1}(T)$.
\end{proof}
\begin{lemma}\label{cardinality}For $n\ge1$ we have $|G_n(T)|=2^{(2^n-1){\rm dim}(T)}$.
\end{lemma}
\begin{proof}From equality (\ref{tensorproduct}) it follows that the subgroup $K_n(T)$ can be written as
$$K_n(T)=\{1+x_nZ~|~Z\in R_{n-1}\otimes T\}.$$
Therefore,  $|K_n(T)|=2^{2^{n-1}{\rm dim}(T)}$.

Let us prove the lemma using induction on $n$. If $n=1$, then from Lemma~\ref{lem:split} we have
\begin{align*}
|G_1(T)|=|K_1(T)|=2^{{\rm dim}(T)}=2^{(2^1-1){\rm dim}(T)},
\end{align*}
and the basis of induction is proved. Assume that $|G_{n-1}(T)|=2^{(2^{n-1}-1){\rm dim}(T)}$. Then  from Lemma~\ref{lem:split} we have
$$|G_n(T)|=|K_n(T)|\cdot |G_{n-1}(T)|=2^{2^{n-1}{\rm dim}(T)}2^{(2^{n-1}-1){\rm dim}(T)}=2^{(2^{n}-1){\rm dim}(T)},$$
and the lemma is proved.
\end{proof}

\section{Exact factorization of groups $G_n(L)$}
The following theorem is the main result of the present paper.
\begin{theorem}\label{maintheorem}For $n\geq 1$ we have $G_n(L)=G_n(N)G_n(M)$, and $G_n(N)\cap G_n(M)=1$. Moreover,
\begin{itemize}
\item[(i)] for $n\geq 1$ the group $G_n(N)$ is abelian;
\item[(ii)] for $n\geq 2$ the group $G_n(M)$ is nilpotent of class $2$;
\item[(iii)] for $n\geq 1$ the group $G_n(L)$ is solvable of class $\lfloor {\rm log}_2(n)\rfloor$.
\end{itemize}
\end{theorem}
\begin{proof}First, using induction on $n$ let us prove that $G_n(N)\cap G_n(M)=1$. If $n=1$, then from Lemma~\ref{lem:split} we have
\begin{align*}
G_1(N)&=K_1(N)=\{1+x_nZ~|~Z\in N\},\\
G_1(M)&=K_1(M)=\{1+x_nZ~|~Z\in M\},
\end{align*}
and since $N\cap M=0$, we have $G_1(N)\cap G_1(M)=1$. Assume that $G_{n-1}(N)\cap G_{n-1}(M)=1$, and let us prove that $G_n(N)\cap G_n(M)=1$. From Lemma~\ref{lem:split} we have
\begin{align*}
G_n(N)&=K_n(N)\rtimes G_{n-1}(N),\\
G_n(M)&=K_n(M)\rtimes G_{n-1}(M),
\end{align*}
therefore, if $X\in G_n(N)\cap G_n(M)$, then $X=A_1B_1=A_2B_2$, where $A_1\in K_n(N)$, $B_1\in G_{n-1}(N)$, $A_2\in K_n(M)$,  $B_2\in G_{n-1}(M)$. By setting $x_n=0$ in the equality $A_1B_1=A_2B_2$ we obtain the equality $B_1=B_2$, and since by the induction hypothesis $G_{n-1}(N)\cap G_{n-1}(M)=1$, we have $B_1=B_2=1$. Therefore from the equality $A_1B_1=A_2B_2$ we have $A_1=A_2$. Since 
\begin{align*}
A_1&\in K_n(N)=\{1+x_nZ~|~Z\in R_{n-1}\otimes N\},\\
A_2&\in K_n(M)=\{1+x_nZ~|~Z\in R_{n-1}\otimes M\},
\end{align*}
and $N\cap M=0$, we have $A_1=A_2=1$. Hence every element $X\in G_n(N)\cap G_n(M)$ is trivial, i.~e. $G_n(N)\cap G_n(M)=1$.

From Lemma~\ref{cardinality} and the equality $G_n(N)\cap G_n(M)=1$ we have the equality
$$|G_n(N)G_n(M)|=|G_n(N)|\cdot|G_n(M)|=2^{(2^n-1)({\rm dim}(N)+{\rm dim}(M))}=2^{(2^n-1){\rm dim}(L)}=|G_n(L)|,$$
therefore $G_n(L)=G_n(N)G_n(M)$. 

Let us prove items (i), (ii), (iii) of the theorem. 

Since $N$ is abelian Lie algebra, from Lemma~\ref{group commutator} it follows that $G_n(N)$ is abelian group. Item (i) is proved. 

Since $[M,M]=kh\le Z(M)$, from Lemma~\ref{group commutator} it follows that $[G_n(M),G_n(M)]\leq Z(G_n(M))$, and $G_n(M)$ is nilpotent of class at most $2$. If $n\geq 2$, then the commutator $[1+x_1u,1+x_2v]=1+x_1x_2h$ is nontrivial, and therefore, $G_n(M)$ is nilpotent of class $2$. Item (ii) is proved. 

In order to prove item (iii), for each $d\geq1$ denote by 
$$
 H_d=\langle 1+x_S X~|~|S|\geq d,\ X\in D\rangle\leq G_n(L),
$$
where $D=[L,L]=\mathcal{L}(e,f,h)$, and let us prove that for $k\geq 1$ the $k$-th derived subgroup $G_n(L)^{(k)}$ of $G_n(L)$ is equal to $H_{2^k}$.

First, let us prove that $H_d$ is a normal subgroup of $G_n(L)$. Consider the generator $1+x_S X$ of $H_d$, where $|S|\geq d$, $X\in D$. Then for  a generator $1+x_PY$ of $G_n(L)$, where $P\neq \varnothing$, $Y\in L$, by Lemma~\ref{group commutator} we have
$$(1+x_PY)^{-1}(1+x_S X)(1+x_PY)=(1+x_S X)[1+x_S X, 1+x_PY]=(1+x_SX)(1+x_Sx_P[X,Y]),$$
therefore $(1+x_PY)^{-1}(1+x_S X)(1+x_PY)$ belongs to $H_d$, and $H_d$ is a normal subgroup of $G_n(L)$.

Now, using induction on $k$ let us prove that $G_n(L)^{(k)}=H_{2^k}$. If $k=1$, then 
$$
 H_{2^k}=H_2=\langle 1+x_S X~|~|S|\geq 2,\ X\in D\rangle.
$$
Consider the generator $1+x_S X$ of $H_2$ and let us prove that $1+x_S X\in G_n(L)^{(1)}$. Since $X\in D=[D,D]$, it can be written as
$$X=[X_1,Y_1]+[X_2,Y_2]+\dots+[X_r,Y_r],$$
for some $X_1,Y_1,X_2,Y_2,\dots,X_r,Y_r\in D$. Since $|S|\geq 2$, it can be written as $S=S_1\sqcup S_2$ for non-empty sets $S_1,S_2\subseteq\{1,2,\dots,n\}$. From Lemma~\ref{group commutator} it follows that $1+x_S X$ can be written as
$$1+x_S X=[1+x_{S_1}X_1, 1+x_{S_2}Y_1][1+x_{S_1}X_2, 1+x_{S_2}Y_2]\dots[1+x_{S_1}X_r, 1+x_{S_2}Y_r],$$
hence, every generator $1+x_S X$ of $H_2$ belongs to $G_n(L)^{(1)}$, and $H_2\leq G_n(L)^{(1)}$.

Let us prove that $G_n(L)^{(1)}\leq H_2$. From Lemma~\ref{group commutator} it follows that for $\varnothing\neq S, P\subseteq\{1,2,\dots,n\}$,  $X,Y\in L$ the equality $[1+x_SX,1+x_PY]=1+x_Sx_P[X,Y]$ holds. Therefore, if $S\cap P\neq \varnothing$, then $[1+x_SX,1+x_PY]=1$, and if  if $S\cap P= \varnothing$, then $[1+x_SX,1+x_PY]=1+x_{S\sqcup P}[X,Y]$. Since $|S\sqcup P|\geq 2$, we conclude that the group commutator $[1+x_SX,1+x_PY]$ of generators of $G_n(L)$ belongs to $H_2$. Since $G_n(L)^{(1)}$ is generated by commutators of generators of $G_n(L)$ and conjugates of this commutators, then due to the normality of $H_2$ in $G_n(L)$, we conclude that   $G_n(L)^{(1)}\leq H_2$. Therefore, $G_n(L)^{(1)}=H_2$, and the basis of induction is proved.

Assume that $G_n(L)^{(k-1)}=H_{2^{k-1}}$, and let us prove that $G_n(L)^{(k)}=H_{2^k}$. Consider the generator $1+x_S X$ of $H_{2^k}$ and let us prove that $1+x_S X\in G_n(L)^{(k)}$. Since $X\in D=[D,D]$, it can be written as
$$X=[X_1,Y_1]+[X_2,Y_2]+\dots+[X_r,Y_r],$$
for some $X_1,Y_1,X_2,Y_2,\dots,X_r,Y_r\in D$. Since $|S|\geq 2^k$, it can be written as $S=S_1\sqcup S_2$ for non-empty $S_1,S_2\subseteq\{1,2,\dots,n\}$ with $|S_1|, |S_2|\geq 2^{k-1}$. From Lemma~\ref{group commutator} it follows that $1+x_S X$ can be written as
$$1+x_S X=[1+x_{S_1}X_1, 1+x_{S_2}Y_1][1+x_{S_1}X_2, 1+x_{S_2}Y_2]\dots[1+x_{S_1}X_r, 1+x_{S_2}Y_r].$$
By the induction hypothesis, all the elements $1+x_{S_1}X_i$, $1+x_{S_2}Y_i$ belong to $G_n(L)^{(k-1)}$, hence, $1+x_S X$ belongs to $G_n(L)^{(k)}$, and $H_{2^k}\leq G_n(L)^{(k)}$.

Let us prove that $G_n(L)^{(k)}\leq H_{2^k}$. By the induction hypothesis the group  $G_n(L)^{(k-1)}$ is generated by the elements  $1+x_S X$, where $|S|\geq 2^{k-1}$, $X\in D$. Therefore the group $G_n(L)^{(k)}$ is generated by the commutators $[1+x_S X, 1+x_PY]$ and its conjugates, where $|S|, |P|\geq 2^{k-1}$, $X,Y\in D$. Since $H_{2^k}$ is normal in $G_n(K)$ in order to prove that $G_n(L)^{(k)}\leq H_{2^k}$ it is enough to prove that all the elements $[1+x_S X, 1+x_PY]$ belong to $H_{2^k}$. From Lemma~\ref{group commutator} it follows that 
$$[1+x_S X, 1+x_PY]=1+x_Sx_P[X,Y]=\begin{cases}1,&S\cap P\neq \varnothing,\\
1+x_{S\sqcup P}[X,Y],&S\cap P= \varnothing.
\end{cases}$$
Since $|S\sqcup P|\geq 2^{k-1}+2^{k-1}=2^k$, we conclude that the group commutator $[1+x_SX,1+x_PY]$ of generators of $G_n(L)$ belongs to $H_{2^k}$, and $G_n(L)^{(k)}=H_{2^k}$. From this equality it follows that $G_n(L)$ is solvable of class $\lfloor {\rm log}_2(n)\rfloor$.
\end{proof}

Using Theorem~\ref{maintheorem} we construct an example of a skew brace $(A,\oplus,\odot)$, such that $(A,\odot)$ is nilpotent, and $A_{\oplus}$ is not solvable. This skew brace gives a positive answer to \cite[Problem 19.90(b)]{KN}.

The following statement is proved in \cite[Theorem~3.3]{SV}. 

\begin{lemma}\label{vendraminconstruction}
Let $G$ be a group, $B,C$ be subgroups of $G$  such that $B\cap C=1$, and $G=BC$. Then the algebraic structure $A=(G,\oplus,\odot)$, where 
\begin{align*}
(b_1c_1)\oplus (b_2c_2)=b_1c_1b_2c_2, &&(b_1c_1)\odot(b_2c_2)=b_1b_2c_2c_1
\end{align*}
for $b_1,b_2\in B, c_1,c_2\in C$ is a skew brace. Moreover, $(A,\oplus)=G$, $(A,\odot)=B\times C$.
\end{lemma}

From Theorem~\ref{maintheorem} it follows that  $G_n(L)=G_n(N)G_n(M)$, and $G_n(N)\cap G_n(M)=1$, therefore, applying Lemma~\ref{vendraminconstruction} to $G_n(L)$ we obtain a skew brace $(A_n,\oplus,\odot)$, such that $(A_n,\oplus)=G_n(L)$ is solvable of class $\lfloor {\rm log}_2(n)\rfloor$, and $(A_n,\odot)=G_n(N)\times G_n(M)$ is nilpotent of class $2$. The infinite direct product $A=A_2\times A_3\times \dots$ gives an example of a skew brace $(A,\oplus,\odot)$, such that $(A,\odot)$ is nilpotent of class $2$, and $(A,\oplus)$ is not solvable.

\section{Declaration on the use of artificial intelligence}
The authors used AI for proofreading. The mathematical ideas and results presented in the article were conceives of and written by the authors without the aid of AI. The authors take full responsibility for all contents.

{\small

\medskip

\medskip

\noindent
Baojun Li\\
School of Mathematics and Statistics, Nantong University, Jiangsu 226019, P. R. China\\
libj0618@outlook.com

~\\
Timur Nasybullov\\
School of Mathematics and Statistics, Nantong University, Jiangsu 226019, P. R. China\\
Novosibirsk State University, Pirogova 1, 630090 Novosibirsk, Russia\\
Sobolev Institute of Mathematics, Acad. Koptyug avenue 4, 630090 Novosibirsk, Russia\\
timur.nasybullov@mail.ru

~\\
L\"u Gong\\
School of Mathematics and Statistics, Nantong University, Jiangsu 226019, P. R. China\\
lieningzai1917@126.com
}
\end{document}